\documentclass[12pt]{amsart}
\usepackage{mathrsfs,latexsym,amsfonts,amssymb,color}
\usepackage[compress]{cite}
\usepackage[hidelinks]{hyperref}
\makeatletter
\@namedef{subjclassname@2020}{\textup{2020} Mathematics Subject Classification}
\makeatother

\newtheorem{theorem}{Theorem}[section]
\newtheorem{lemma}[theorem]{Lemma}
\newtheorem{corollary}[theorem]{Corollary}
\newtheorem{question}[theorem]{Question}
\theoremstyle{definition}
\newtheorem{definition}[theorem]{Definition}
\newtheorem{proposition}[theorem]{Proposition}
\newtheorem{remark}[theorem]{Remark}
\newtheorem{example}[theorem]{Example}
\newtheorem{problem}[theorem]{Problem}
\newtheorem{claim}{Claim}
\newtheorem*{claim*}{Claim}
\newtheorem{step}{Step}

\begin{document}
\title[Statistically characterized subgroups]
{Statistically characterized subgroups of topological abelian groups}

\author{Lingsheng Zhong}
\address{(Lingsheng Zhong): School of Mathematics and Statistics, Shaanxi Normal University, Xi'an, Shaanxi 710119, P. R. China}
\email{lingshengz1129@163.com}

\author{Zhongbao Tang}
\address{(Zhongbao Tang): School of Mathematics and Statistics,
Minnan Normal University, Zhangzhou, Fujian 363000, P. R. China}
\email{tzbao84@163.com}

\author{Bin Zhao$^{\ast}$}
\address{(Bin Zhao): School of Mathematics and Statistics, Shaanxi Normal University, Xi'an, Shaanxi 710119, P. R. China}
\email{zhaobin@snnu.edu.cn}

\thanks{This research is supported by the National Natural Science Foundation of China (No.~12331016) and the Fujian Provincial Natural Science Foundation of China (No.~2025J01360)}
\thanks{$^{\ast}$Corresponding author: Bin Zhao.}

\begin{abstract}
Motivated by the problems posed by Dikranjan et al. \cite{DDB,DSG}, we investigate statistically characterized subgroups of topological abelian groups.
In the general case, we prove that every characterized subgroup of a topological abelian group is also statistically characterized. This allows us to give affirmative answers to two open questions \cite[Question 7.12 and 7.13]{DSG}.
In the compact case, we obtain the following two results: (1) the whole group $G$ is statistically characterized by a sequence $(u_n)_{n \in \mathbb{N}}$ in
$\widehat{G}$ if and only if $\{n \in \mathbb{N}: u_n\neq\theta\}$ has asymptotic density zero,
where $\theta$ is the neutral element of the dual group $\widehat{G}$;
(2) a closed subgroup $H$ of $G$ is statistically characterized if and only if $H$ is a $G_{\delta}$-subgroup of $G$.
In the compact metrizable case, we show that for any analytic \(P\)-ideal \(\mathcal{I}\) on \(\mathbb{N}\), \(\mathcal{I}\)-characterized subgroups of such groups are Polishable. In particular, for the specific case \(\mathcal{I} = \mathcal{I}_d\), we construct a new metric that does not rely on any submeasure and is simpler in form, which also makes the corresponding statistically characterized subgroups Polishable.
\end{abstract}

\maketitle

\section{Introduction}
\subsection{Notation and Terminology}\mbox{}

Throughout the paper, $\mathbb{N}$ denotes the set of positive integers; $\mathbb{Z}$, $\mathbb{Q}$ and $\mathbb{R}$ stand for the groups of integers, rationals, and reals, respectively.
Let $\mathbb{T}=\mathbb{R}/\mathbb{Z}$ be the circle group written additively, and let $\|\cdot\|:\mathbb{T}\to [0,1/2]$ be the norm on $\mathbb{T}$ defined by $\|x\|:=\min{\left\{|r-z|:z \in \mathbb{Z}\right\}}$ for every $x=r+\mathbb{Z}\in \mathbb{T}$.

All topological groups are assumed to be Hausdorff.
For a topological abelian group $G$, we denote by $\widehat{G}$ its dual group of all continuous characters $\chi: G \to \mathbb{T}$ endowed with the compact-open topology, and let $\theta$ be the neutral element of  $\widehat{G}$.

Readers may consult \cite{ADG} for notation and terminology not given here.

\subsection{Motivation and Background}\mbox{}

Characterized subgroups have been widely studied in various areas of mathematics, such as topological algebra, number theory, harmonic analysis, and descriptive set theory \cite{SDG}.
The motivation for studying these subgroups can be traced back to the distribution of sequences of multiples of a given real number modulo 1.
Occasionally, the interest in the same type of sets also arises from a completely different direction. The notion of characterized subgroups has evolved over the years as a generalization of that of torsion subgroups. Historically, the most extensively studied are those of the circle group (also known as topological $\textbf{a}$-torsion subgroups). These subgroups also find applications in Diophantine approximation, dynamical systems, and ergodic theory (see \cite{BS,PS,W}).

In subsequent developments, the notion of characterized subgroups was extended from the circle group to general topological abelian groups (first introduced in \cite{D}).
The motivation for studying this general case can be summarized as follows: First, it is a natural generalization of the notion of characterized subgroups of the circle group; second, it can be applied to study and characterize the class of all maximally almost periodic groups; third, it is closely related to the study of \(T\)-sequences and \(TB\)-sequences in topological abelian groups.
Over the past two decades or more, this topic has been widely investigated, yielding numerous results, especially in the compact and compact metrizable cases (see \cite{BSW,DG,DGI,DI,DK,DMT,G,G2}).
For a more comprehensive historical background on characterized subgroups, we refer the reader to \cite{SDG,DSG,DG,Im}.

\begin{definition}\cite{SDG}
Let $G$ be a topological abelian group, $\mathbf{u} = (u_n)_{n\in\mathbb{N}}$ be a sequence in $\widehat{G}$, and $\textbf{a} = (a_n)_{n\in\mathbb{N}}$ be a sequence of integers.
The following are subgroups of $G$:
\[
s_{\mathbf{u}}(G) := \{x \in G : u_n(x) \to 0 \text{ in } \mathbb{T}\} \quad \text{and} \quad
t_{\textbf{a}}(G): = \{x \in G : a_n x \to 0 \text{ in } G\} .
\]
A subgroup $H$ of $G$ is called a {\it characterized subgroup} if $H=s_{\textbf{u}}(G)$ for some sequence $\textbf{u}$ in $\widehat{G}$; in this case, we also say $H$ is characterized (by \textbf{u}).
A subgroup $H$ of $G$ is called a \textit{topological $\mathbf{a}$-torsion subgroup} if there exists a sequence of integers $\textbf{a}$ such that $H=t_{\textbf{a}}(G)$.

Since $\widehat{\mathbb{T}} = \mathbb{Z}\), \(s_{\mathbf{u}}(\mathbb{T}) = t_{\textbf{a}}(\mathbb{T})$, where $u_n : x \mapsto a_n x\) for all \(n \in \mathbb{N}$.
\end{definition}

In 2020, Dikranjan, Das and Bose introduced the statistically characterized subgroups of the circle group by replacing usual convergence with the weaker notion of statistical convergence \cite{DDB}.
Since then, this new class of subgroups has been intensively explored and extended (see \cite{BDH,DBS,DGG,DGS,DGO,DasExpo,DasJLMS,Gh,WA}).
In 2023, Das and Ghosh investigated a more general notion---the $\mathcal{I}$-characterized subgroups of the circle group \cite{DasG} via the concept of $\mathcal{I}$-convergence.
In particular, in 2025, Dikranjan et al. provided a systematic survey of recent developments and open problems concerning statistically and $\mathcal{I}$-characterized subgroups of the circle group \cite{DSG}.
As characterized subgroups can be naturally extended from the circle group to general topological abelian groups, it is reasonable to explore statistically and $\mathcal{I}$-characterized subgroups in this setting. Consequently, at the end of their paper, they posed the following general problems:

\begin{problem}\cite{DDB,DSG}
Study the statistically characterized subgroups of the compact abelian groups. Are they Borel sets?
\end{problem}

\begin{problem}\cite{DSG}
Study the \(\mathcal{I}\)-characterized subgroups of the compact abelian groups. Are they Borel sets in case \(\mathcal{I}\) is an analytic \(P\)-ideal?
\end{problem}

Very recently, Au{\ss}enhofer et al. \cite{LDA} made initial progress in this direction. Specifically, they studied the relation between $\mathcal{I}$-characterized subgroups of topological abelian groups and ideal versions of $T$- and $TB$-sequences.
They also proved that if $\mathcal{I}$ is an analytic $P$-ideal on $\mathbb{N}$ and $G$ is a compact abelian group, then every $\mathcal{I}$-characterized subgroup of $G$ is an $F_{\sigma\delta}$-set.

Although $\mathcal{I}$-characterized subgroups provide a more general framework, the study of statistically characterized subgroups remains important. On the one hand, statistical convergence is defined via asymptotic density, which allows us to measure the ``size'' of sets. In contrast, general ideals often lack such density functions.  On the other hand, though many results for the statistical case cannot be extended directly to arbitrary ideals, the study of statistically characterized subgroups can still provide valuable method references for investigating general $\mathcal{I}$-characterized subgroups.
That is why Dikranjan et al. \cite{DSG} posed them as two general problems.

In this paper, we focus primarily on statistically characterized subgroups of topological abelian groups, while general $\mathcal{I}$-characterized subgroups are discussed only briefly.
The paper is organized as follows:

Section 2 presents the necessary definitions and preliminary notions.

In Section 3, we investigate some basic properties of statistically characterized subgroups of topological abelian groups (not necessarily compact).
Specifically, we study finite intersections, finite products, and provide counterexamples demonstrating that these subgroups are not invariant under sequence rearrangements.
In particular, we prove that every characterized subgroup of a topological abelian group is also statistically characterized (Theorem \ref{th311}). This allows us to give affirmative answers to two open questions \cite[Question 7.12 and 7.13]{DSG}.

In Section 4, we consider the statistically characterized subgroups of compact abelian groups.
We mainly prove the following two results: (1) the whole group $G$ is statistically characterized by a sequence $(u_n)_{n \in \mathbb{N}}$ in
$\widehat{G}$ if and only if $\{n \in \mathbb{N}: u_n\neq\theta\}$ has asymptotic density zero (Theorem \ref{th401});
(2) a closed subgroup $H$ of $G$ is statistically characterized if and only if $H$ is a $G_{\delta}$-subgroup of $G$ (Theorem \ref{th407}).
Moreover, we extend the latter result to $\mathcal{I}$-characterized subgroups for any analytic \(P\)-ideal \(\mathcal{I}\) on \(\mathbb{N}\).

In Section 5, we study the Polishability of statistically characterized subgroups of compact metrizable abelian groups. Using analogous methods from \cite{L} for the circle group, we first prove that for any analytic \(P\)-ideal \(\mathcal{I}\) on \(\mathbb{N}\), \(\mathcal{I}\)-characterized subgroups of compact metrizable abelian groups are Polishable.
However, the corresponding metric relies on a finite lower semicontinuous submeasure and is somewhat complicated.
To simplify this, for the specific case \(\mathcal{I} = \mathcal{I}_d\), we construct a new metric that does not rely on any submeasure and is simpler in form, which also makes the corresponding statistically characterized subgroups Polishable.

\section{Preliminaries}
In the sequel, we use a single boldface character such as $\mathbf{u}$ to denote a sequence $\mathbf{u} = (u_n)_{n\in\mathbb{N}}$ whenever no confusion can arise.
Sometimes, the index set is omitted, and the sequence is simply denoted by $(u_n)$.

\begin{definition}\cite{DSG}
A non-empty subfamily $\mathcal{I}$ of $\mathcal{P}(\mathbb{N})$ is an
\textit{ideal} on $\mathbb{N}$, if
\begin{itemize}
\item[(1)] $A \cup B \in \mathcal{I}$ for every $A, B \in \mathcal{I}$;

\item[(2)] if $A \subseteq{B}$ and $B \in \mathcal{I}$, then $A \in \mathcal{I}$.
\end{itemize}

An ideal $\mathcal{I}$ on $\mathbb{N}$ is called:
\begin{itemize}
 \item \textit{proper}, if $\mathcal{I} \neq \mathcal{P}(\mathbb{N})$;
 \item \textit{free}, if $\{n\} \in \mathcal{I}$ for every $n \in \mathbb{N}$;
 \item a \textit{$P$-ideal}, if for each sequence $(I_n)_{n \in \mathbb{N}}$ of sets in $\mathcal{I}$ there exists a set $I \in \mathcal{I}$ such that $I_n \setminus I$ is finite for all $n \in \mathbb{N}$.
\end{itemize}
\end{definition}

Obviously, an ideal $\mathcal{I}$ on $\mathbb{N}$ is free if and only if $\mathcal{I}$ contains the ideal $\mathcal{I}_{f}$ of all finite subsets of $\mathbb{N}$.
For a proper ideal $\mathcal{I}$ on $\mathbb{N}$, the family $\mathcal{F}(\mathcal{I}):=
\{\mathbb{N}\setminus I: I\in \mathcal{I}\}$ forms a filter on $\mathbb{N}$.

Throughout the paper, all ideals $\mathcal{I}$ on $\mathbb{N}$ are assumed to be proper and free.

\begin{definition}\cite{DSG}
A \textit{submeasure} on $\mathbb{N}$ is a function $\varphi \colon \mathcal{P}(\mathbb{N}) \to \mathbb{R}_{\geq 0} \cup \{+\infty\}$ such that:
\begin{itemize}
\item[(1)] $\varphi(\emptyset) = 0$;

\item[(2)] if $A \subseteq B \subseteq \mathbb{N}$, then $\varphi(A) \leq \varphi(B)$;

\item[(3)] for all $A, B \in \mathcal{P}(\mathbb{N})$, $\varphi(A \cup B) \leq \varphi(A) + \varphi(B)$.
\end{itemize}

A submeasure \(\varphi\) such that \(\varphi(A)\) is finite for all \(A \in \mathcal{P}(\mathbb{N})\), will be called a \textit{finite submeasure}.
\end{definition}

Note that the Boolean ring \((\mathcal{P}(\mathbb{N}), \triangle, \cap)\) is isomorphic to \(\mathbb{Z}(2)^{\mathbb{N}}\), so we can identify these two rings and equip \(\mathbb{Z}(2)^{\mathbb{N}}\) with the product of the discrete topology of \(\mathbb{Z}(2)\), making it a compact metric space.
Therefore, an ideal \(\mathcal{I}\) on \(\mathbb{N}\) is called \textit{analytic} if it is an analytic subset of \(\mathbb{Z}(2)^{\mathbb{N}}\) \cite{DSG}.

Let \(X\) be a metric space. A function \(f: X \to [0,\infty]\) is called \textit{lower semicontinuous} if for every sequence \((x_n)\) in \(X\) converging to \(x \in X\), one has \(\liminf_{n \to \infty} f(x_n) \ge f(x)\).
In the sequel we briefly refer to a lower semicontinuous submeasure as a \textit{lscsm}.
For any lscsm \(\varphi\), Solecki \cite{SA} defined the \textit{exhaustive ideal}
\[
\operatorname{Exh}(\varphi) := \left\{ A \subseteq \mathbb{N} : \lim_{n \to \infty} \varphi(A \setminus [1, n]) = 0 \right\}.
\]

\begin{theorem}\cite[Theorem 3.1]{SA}\label{th515}
Every analytic \(P\)-ideal on \(\mathbb{N}\) is of the form \(\operatorname{Exh}(\varphi)\) for some finite lscsm \(\varphi\) on \(\mathbb{N}\).
\end{theorem}

\begin{definition}\cite{Di}
For \(m,n \in \mathbb{N}\) with \(m \leq n\), let \([m,n]\) denote the set \(\{m, m+1, m+2, ..., n\}\). By \(|A|\) we denote the cardinality of a set \(A\). The \textit{lower} and the \textit{upper asymptotic density} of \(A \subseteq \mathbb{N}\) are defined by
\[
\underline{d}(A) = \liminf_{n \to \infty} \frac{|A \cap [1,n]|}{n} \quad \text{and} \quad \overline{d}(A) = \limsup_{n \to \infty} \frac{|A \cap [1,n]|}{n}.
\]
If \(\underline{d}(A) = \overline{d}(A)\), the \textit{asymptotic density} of \(A\) is said to exist and is denoted by \(d(A)\). It is easy to check that \(\mathcal{I}_d = \{A \subseteq \mathbb{N} : d(A) = 0\}\) forms a proper free ideal on $\mathbb{N}$ (like $\mathcal{I}_{f}$, it is known that \(\mathcal{I}_d\) is also an analytic \(P\)-ideal).
\end{definition}

\begin{definition}\cite{Das}
Let $X$ be a topological space. A sequence $(x_n)$ in $X$ is said to \textit{$\mathcal{I}$-converge} to a point $x\in X$, denoted by $x_n \xrightarrow{\mathcal{I}} x$, if $\{n\in \mathbb{N}: x_n \notin U\}\in\mathcal{I}$ for every $U \in \mathcal{U}(x)$, where $\mathcal{U}(x)$ denotes the neighborhood filter of $x$ in $X$.

For $\mathcal{I}=\mathcal{I}_f$, $\mathcal{I}_{f}$-convergence coincides with the usual convergence; for $\mathcal{I}=\mathcal{I}_d$, $\mathcal{I}_{d}$-convergence coincides with the \textit{statistical convergence}.
\end{definition}

\begin{definition}\label{def207}
For an ideal \(\mathcal{I}\) on \(\mathbb{N}\), a subgroup \(H\) of a topological abelian group \(G\) is called \textit{\(\mathcal{I}\)-characterized} by a sequence \(\mathbf{u} = (u_n)\) in \(\widehat{G}\) if
\[
H = s_{\mathbf{u}}^{\mathcal{I}}(G) := \{x \in G : u_n(x) \xrightarrow{\mathcal{I}} 0 \text{ in } \mathbb{T}\}.
\]

When \(\mathcal{I} = \mathcal{I}_{f}\), the $\mathcal{I}_f$-characterized subgroups are precisely the \textit{characterized subgroups} of \(G\). Analogously, when \(\mathcal{I} = \mathcal{I}_d\), we obtain the \textit{statistically characterized subgroups} of \(G\).
\end{definition}

\begin{remark}
Although the above concept was proposed in \cite{DSG} for compact abelian groups, the definition itself does not rely on compactness. Hence, we present here the general case.
\end{remark}

\section{General case: some basic properties and answers to two open questions}
Let $G$ be a topological abelian group. Denote by $\mathfrak{Char}^{\mathcal{I}_d}(G)$ (resp., $\mathfrak{Char}(G)$) the family of all subgroups of $G$ that are statistically characterized (resp., characterized).

Recall that $\mathfrak{Char}(G)$ is closed under finite intersections \cite[Lemma 5]{DGI}.
It is natural to ask whether the same holds for $\mathfrak{Char}^{\mathcal{I}_d}(G)$. In what follows, we show that $\mathfrak{Char}^{\mathcal{I}_d}(G)$ is also closed under finite intersections.

\begin{lemma}\label{lem202}
Let $X$ be a topological space and $(x_n)_{n \in \mathbb{N}}$ a sequence in $X$. Then $x_n \xrightarrow{{\mathcal{I}_d}} x \in X$ if and only if $x_{2n} \xrightarrow{{\mathcal{I}_d}} x$ and $x_{2n-1} \xrightarrow{{\mathcal{I}_d}} x$.
\end{lemma}
\begin{proof}
$(\Rightarrow)$ If $x_n \xrightarrow{{\mathcal{I}_d}} x$, then for each $U \in \mathcal{U}(x)$, we have
$A_1=\{n \in \mathbb{N}: x_n\notin U\} \in \mathcal{I}_{d}.$
Let
\begin{center}
$B_1=\{n\in A_1: n=2k, k \in \mathbb{N}\}=\{2b_1, 2b_2,\ldots\}$.
\end{center}
Since $A_1 \in \mathcal{I}_{d}$ and $B_1\subseteq A_1$, it follows that $B_1 \in \mathcal{I}_{d}$.
Let ${B_1}'=\{b_1, b_2,\ldots\}$.
For the subsequence $(x_{2n})_{n \in \mathbb{N}}$ of $(x_{n})_{n \in \mathbb{N}}$,
the set $\{n \in \mathbb{N}: x_{2n} \notin U\}=B_1'$.
Since $d({B_1}')=2d(B_1)=0$, we have ${B_1}' \in \mathcal{I}_{d}$, which implies that $(x_{2n})_{n \in \mathbb{N}}$ converges statistically to $x$.

Let $C_1=\{n\in A_1: n=2k-1, k \in \mathbb{N}\}=\{2c_{1}-1, 2c_{2}-1,\ldots\}$.
Similarly, we can prove that $(x_{2n-1})_{n \in \mathbb{N}}$ converges statistically to $x$.

$(\Leftarrow)$ Suppose that $x_{2n}\xrightarrow{{\mathcal{I}_d}} x$ and $x_{2n-1} \xrightarrow{{\mathcal{I}_d}} x$.
Then, for each $U \in \mathcal{U}(x)$, the sets $B_2=\{n \in \mathbb{N}:x_{2n} \notin U \}$
and $C_2=\{n \in \mathbb{N}:x_{2n-1}\notin U\}$ both belong to $\mathcal{I}_{d}$.
Let
\begin{center}
${B_2}'=\{n \in \mathbb{N}:n=2b, b\in B_2\}$ and ${C_2}'=\{n \in \mathbb{N}:n=2c-1, c\in C_2\}$.
\end{center}
It is clear that $d({B_2}')=\frac{1}{2}d(B_2)=0$ and $d({C_2}')=\frac{1}{2}d(C_2)=0$.
Thus, ${B_2}' \in \mathcal{I}_{d}$ and ${C_2}' \in \mathcal{I}_{d}$.
Let $A_2={B_2}' \cup {C_2}' \in \mathcal{I}_{d}$. Then $\{n \in \mathbb{N}:x_n \notin U\}=A_2 \in \mathcal{I}_{d}$.
It follows that $(x_{n})_{n \in \mathbb{N}}$ converges statistically to $x$.
\end{proof}

\begin{remark}
Lemma \ref{lem202} can be naturally extended to the case of any finite number of subsequences. More precisely, for any integer \(k \ge 1\), we have
\[
x_n \xrightarrow{\mathcal{I}_d} x \quad \text{if and only if} \quad x_{kn-i} \xrightarrow{\mathcal{I}_d} x \quad \text{for all } i = 0, 1, \dots, k-1.
\]
\end{remark}

\begin{theorem}\label{pro203}
$\mathfrak{Char}^{\mathcal{I}_d}(G)$ is closed under finite intersections.
\end{theorem}

\begin{proof}
It suffices to prove the statement for two subgroups.

Let ${\bf u}, {\bf v} \in {\widehat{G}}^{\mathbb{N}}$. Define a sequence ${\bf w}=(w_n) \in {\widehat{G}}^{\mathbb{N}}$ by
$w_{2n}=u_n$ and $w_{2n-1}=v_n$ for every $n \in \mathbb{N}$.
By Lemma \ref{lem202}, for any $x \in G$, $w_n(x) \xrightarrow{{\mathcal{I}_d}} 0_{\mathbb{T}}$ if and only if $u_{n}(x) \xrightarrow{{\mathcal{I}_d}} 0_{\mathbb{T}}$ and $v_{n}(x) \xrightarrow{{\mathcal{I}_d}} 0_{\mathbb{T}}$. This implies that $s_{\bf u}^{\mathcal{I}_d}(G) \cap s_{\bf v}^{\mathcal{I}_d}(G)=s^{\mathcal{I}_d}_{{\bf w}}(G)$, which completes the proof.
\end{proof}

We now show that under suitable hypotheses the property of being a statistically characterized subgroup is transitive.

\begin{proposition}
Let $G$ be a topological abelian group with subgroups $G_0\leq G_1\leq G_2$ such that $G_1$ is dually embedded in $G_2$.
If $G_0 \in \mathfrak{Char}^{\mathcal{I}_{d}}(G_1)$ and $G_1 \in \mathfrak{Char}^{\mathcal{I}_{d}}(G_2)$, then $G_0 \in \mathfrak{Char}^{\mathcal{I}_{d}}(G_2)$.
\end{proposition}

\begin{proof}
Choose ${\bf u} \in {\widehat{G_1}}^{\mathbb{N}}$ and ${\bf v}\in {\widehat{G_2}}^{\mathbb{N}}$ such that $G_0=s_{\bf u}^{\mathcal{I}_{d}}(G_1)$ and $G_1=s_{\bf v}^{\mathcal{I}_{d}}(G_2)$.
Since $G_1$ is dually embedded in $G_2$, each $u_n$ extends to a continuous character $u^{\ast}_n$ of $G_2$.
Let ${\bf u}^{\ast}=(u_n^{\ast})\in {\widehat{G_2}}^{\mathbb{N}}$.
Define ${\bf w}=(w_n) \in {\widehat{G_2}}^{\mathbb{N}}$ by $w_{2n}=u_n^{\ast}$ and $w_{2n-1}=v_n$ for every $n \in \mathbb{N}$.
It follows from Theorem \ref{pro203} that
$$s_{\bf w}^{\mathcal{I}_{d}}(G_2)=s_{{\bf u}^{\ast}}^{\mathcal{I}_{d}}(G_2)\cap s_{\bf v}^{\mathcal{I}_{d}}(G_2)=s_{{\bf u}^{\ast}}^{\mathcal{I}_{d}}(G_2)\cap G_1=s_{{\bf u}}^{\mathcal{I}_{d}}(G_1)=G_0.$$
Therefore, $G_0 \in \mathfrak{Char}^{\mathcal{I}_{d}}(G_2)$, which completes the proof.
\end{proof}

By applying Lemma \ref{lem202}, we can also obtain the following inclusion for finite products.

\begin{theorem}
For each $n \in \mathbb{N}$, $\prod\limits_{i=1}^{n}\mathfrak{Char}^{\mathcal{I}_d}(G_i) \subseteq \mathfrak{Char}^{\mathcal{I}_d}\left(\prod\limits_{i=1}^{n}G_i\right)$.
\end{theorem}

\begin{proof}
It suffices to prove the statement for two groups.

Suppose
\begin{center}
$s^{\mathcal{I}_d}_{\bf u}(G_1) \in \mathfrak{Char}^{\mathcal{I}_d}(G_1)$ and $s^{\mathcal{I}_d}_{\bf v}(G_2) \in \mathfrak{Char}^{\mathcal{I}_d}(G_2)$.
\end{center}
Define a sequence ${\bf w}=(w_n)$ in $\widehat{G_1\!\times\! G_2}$ by
\begin{center}
$w_{2n}(x,y)=u_n(x)$ and $w_{2n-1}(x,y)=v_n(y)$ for every $n \in \mathbb{N}$.
\end{center}
By Lemma \ref{lem202}, for any $(x,y)\in G_1\!\times\! G_2$, $w_n(x,y) \xrightarrow{{\mathcal{I}_d}} 0_{\mathbb{T}}$ if and only if $u_{n}(x) \xrightarrow{{\mathcal{I}_d}} 0_{\mathbb{T}}$ and $v_{n}(y) \xrightarrow{{\mathcal{I}_d}} 0_{\mathbb{T}}$. Thus, $s^{\mathcal{I}_d}_{\bf u}(G_1)\! \times\! s^{\mathcal{I}_d}_{\bf v}(G_2) =s^{\mathcal{I}_d}_{\bf w}(G_1\!\times\! G_2) \in \mathfrak{Char}^{\mathcal{I}_d}(G_1\!\times\! G_2)$.
\end{proof}

However, the converse inclusion $\mathfrak{Char}^{\mathcal{I}_d}\left(\prod\limits_{i=1}^{n}G_i\right)\subseteq \prod\limits_{i=1}^{n}\mathfrak{Char}^{\mathcal{I}_d}(G_i)$ does not hold in general, as the following example shows.

\begin{example}
Let $\mathcal{I}$ be an ideal on $\mathbb{N}$ and let $G_1=G_2=\mathbb{T}$. Define a sequence ${\bf w}=(w_n)$ in $\widehat{\mathbb{T}^{2}}$ by $w_n(x,y)=x-y$ for every $n \in \mathbb{N}$. Then
$$s^{\mathcal{I}}_{\bf w}(\mathbb{T}^{2})=\Delta:=\{(x,x): x \in \mathbb{T}\}\notin \mathfrak{Char}^{\mathcal{I}_d}(\mathbb{T})\!\times\!\mathfrak{Char}^{\mathcal{I}_d}(\mathbb{T}).$$
Indeed, if $\Delta=H_1 \times H_2$ for some subgroups $H_1, H_2$, then $H_1 = H_2 = \mathbb{T}$. It follows that $\Delta=\mathbb{T}^{2}$, which is a contradiction.
\end{example}

It is known that the convergence of a sequence is invariant under permutations.
Thus, if $\bf v$ is any permutation of $\bf u$, then $s_{\bf u}(G)=s_{\bf v}(G)$ \cite[Lemma 5]{DGI}. However, the analogous statement does not hold for statistically characterized subgroups.

\begin{example}
Let $G=\mathbb{T}$. Consider the sequence $(a_n)$ defined by
\[
a_n =
\begin{cases}
1, & \text{if } n = k^2 \text{ for some } k \in \mathbb{N}, \\
2, & \text{otherwise}.
\end{cases}
\]
Let $\pi$ be a permutation of $\mathbb{N}$ such that $\pi$ maps all even numbers onto square numbers and all odd numbers onto non-square numbers. Then $\frac{1}{2} \in t_{(a_n)}^{\mathcal{I}_d}(\mathbb{T})$, whereas $\frac{1}{2} \notin t_{(a_{\pi(n)})}^{\mathcal{I}_d}(\mathbb{T})$. Thus, $t_{(a_n)}^{\mathcal{I}_d}(\mathbb{T}) \neq t_{(a_{\pi(n)})}^{\mathcal{I}_d}(\mathbb{T})$.
\end{example}

In fact, we have the following more general result.

\begin{proposition}
Let $\mathcal{I}$ be an ideal on $\mathbb{N}$, and let $G$ be a topological abelian group such that $\widehat{G}\neq \{\theta\}$. Then $s_{\bf u}^{\mathcal{I}}(G)=s_{\pi({\bf u})}^{\mathcal{I}}(G)$ for every ${\bf u}\in \widehat{G}^{\mathbb{N}}$ and every permutation $\pi$ of $\mathbb{N}$ if and only if $\mathcal{I}=\mathcal{I}_{f}$, where $\pi({\bf u})$ stands for the sequence $(u_{\pi(n)})$.
\end{proposition}

\begin{proof}
$(\Leftarrow)$ This is trivial.

$(\Rightarrow)$ Since $\widehat{G}\neq \{\theta\}$, there exist $v \in \widehat{G}$ and $g \in G$ such that $v(g) \neq 0_{\mathbb{T}}$.
If $\mathcal{I}\neq \mathcal{I}_{f}$, then there exists $I \in \mathcal{I}$ such that both $I$ and $\mathbb{N}\setminus I$ are infinite.
Define the sequence ${\bf u}=(u_n)_{n \in \mathbb{N}}$ by
\[
u_n =
\begin{cases}
v, & \text{if } n \in I, \\
\theta, & \text{if } n \in \mathbb{N}\setminus I.
\end{cases}
\]
Let $\pi$ be a permutation of $\mathbb{N}$ which maps $I$ onto $\mathbb{N} \setminus I$ and vice versa.
Then $g \in s_{\bf u}^{\mathcal{I}}(G)$, but $g \notin s_{\pi({\bf u})}^{\mathcal{I}}(G)$.
Hence, $s_{\bf u}^{\mathcal{I}}(G)\neq s_{\pi({\bf u})}^{\mathcal{I}}(G)$, which completes the proof.
\end{proof}

Recall that every characterized subgroup of a topological abelian group is an $F_{\sigma\delta}$-set.
Most recently, Au{\ss}enhofer et al. proved that if $\mathcal{I}$ is an analytic $P$-ideal on $\mathbb{N}$ and $G$ is a compact abelian group, then every $\mathcal{I}$-characterized subgroup of $G$ is an $F_{\sigma\delta}$-set \cite[Theorem 6.5]{LDA}. Since their proof does not rely on the compactness of $G$, this result remains true for every topological abelian group.
\begin{theorem}\label{th207}
Let $\mathcal{I}$ be an analytic $P$-ideal on $\mathbb{N}$, $G$ a topological abelian group and ${\bf{u}}$ a sequence in $\widehat{G}$. Then $s^{{\mathcal{I}}}_{{\bf u}}(G)$ is an $F_{\sigma\delta}$-set of $G$.
\end{theorem}

In \cite{DSG}, Dikranjan et al. show that $\mathfrak{Char}^{\mathcal{I}_d}(\mathbb{T}) \nsubseteq \mathfrak{Char}(\mathbb{T})$. It is natural to ask whether the converse inclusion is true.
Thus, they posed the following open question:

\begin{question}\cite[Questions 7.12]{DSG}
Is $\mathfrak{Char}(\mathbb{T})$ contained in $\mathfrak{Char}^{\mathcal{I}_d}(\mathbb{T})$? Namely, are all characterized subgroups of $\mathbb{T}$ also statistically characterized?
\end{question}

Recall that all countable subgroups of a compact metrizable abelian group are characterized \cite{BSW, DK}.
Since $\mathbb{T}$ is such a group, all its countable subgroups are characterized.
Therefore, they naturally posed another open question:

\begin{question}\cite[Questions 7.13]{DSG}
Are all countable subgroups of $\mathbb{T}$ statistically characterized? More specifically:

\begin{enumerate}
    \item[(a)] does $\mathfrak{Char}^{\mathcal{I}_d}(\mathbb{T})$ contain $\mathbb{Q}/\mathbb{Z}$?
    \item[(b)] does $\mathfrak{Char}^{\mathcal{I}_d}(\mathbb{T})$ contain all infinite cyclic subgroups of $\mathbb{T}$?
\end{enumerate}
\end{question}

The following theorem allows us to give affirmative answers to the above two open questions.

\begin{theorem}\label{th311}
For every topological abelian group $G$, $\mathfrak{Char}(G)\subseteq \mathfrak{Char}^{\mathcal{I}_d}(G)$.
\end{theorem}

\begin{proof}
Suppose that $s_{\bf u}(G) \in \mathfrak{Char}(G)$, where ${\bf u}=(u_n)$ is a sequence in $\widehat {G}$. We prove that $s_{\bf u}(G) \in \mathfrak{Char}^{\mathcal{I}_d}(G)$.
For that, we need to construct a sequence ${\bf v}=(v_m)$ in $\widehat{G}$ such that $s_{\bf u}(G)=s^{\mathcal{I}_{d}}_{\bf v}(G)$.

Let $b_{1}=1, b_n=n\cdot c_{n-1}~(n \geq 2)$, where
$$c_n=\sum_{i=1}^n{b_i}.$$
It is easy to prove that
$$\dfrac{b_n}{c_n}=\dfrac{n}{n+1}\to 1\quad(n \to \infty).$$
Divide $\mathbb{N}$ into the following form:
\[
\mathbb{N}=\bigcup_{n=1}^{\infty}[c_{n-1}+1, c_n],~~c_0=0.
\]
Then, the family of subsets $\{[c_{n-1}+1, c_n]\}_{n \in \mathbb{N}}$ are mutually disjoint, and $|[c_{n-1}+1, c_n]|=b_n$ for every $n \in \mathbb{N}$.

Define the sequence $\mathbf{v} = (v_m)$ in $\widehat{G}$ such that $v_m = u_n$ if and only if
$m \in [c_{n-1}+1, c_n]$. We prove that  $s_{\bf u}(G)= s_{\mathbf{v}}^{\mathcal{I}_d}(G)$.

Let $x \in s_{\bf u}(G)$. Then, for each $\varepsilon>0$, the set $A_{\varepsilon}=\{n \in \mathbb{N}: \|u_n(x)\|\geq \varepsilon\}$ is finite. Let $B_{\varepsilon}=\{m \in \mathbb{N}: \|v_{m}(x)\|\geq \varepsilon\}.$ By the definition of $(v_m)$, we have
$$ B_{\varepsilon}\subseteq \bigcup_{n \in A_{\varepsilon}}[c_{n-1}+1, c_n].$$
Therefore, $B_{\varepsilon}$ is finite, it follows that $B_{\varepsilon} \in \mathcal{I}_{d}$.
Thus, $v_{m}(x) \xrightarrow{\mathcal{I}_d}0_{\mathbb{T}}$, which implies that $x \in s^{\mathcal{I}_{d}}_{\bf v}(G)$.

Conversely, if $x \notin s_{\bf u}(G)$, then there exists $\varepsilon_0>0$ such that the set $A_{\varepsilon_{0}}=\{n \in \mathbb{N}: \|u_n(x)\|\geq \varepsilon_{0}\}$ is infinite. Let $B_{\varepsilon_{0}}=\{m \in \mathbb{N}:\|v_{m}(x)\|\geq \varepsilon_{0}\}$. Then
\[
\limsup_{m \to \infty}\frac{|B_{\varepsilon_{o}}\cap [1,m]|}{m}\geq \limsup_{n \to \infty,~n \in A_{\varepsilon_{0}}}\frac{|B_{\varepsilon_{0}}\cap[1,c_n]|}{c_n}\geq\lim_{n \to \infty,~n \in A_{\varepsilon_{0}}}\frac{b_n}{c_n}=1.
\]
Thus, $B_{\varepsilon_{0}} \notin \mathcal{I}_{d}$, which implies that $v_m(x) \overset{\mathcal{I}_d}\nrightarrow0_{\mathbb{T}}$. Therefore, $x \notin s^{\mathcal{I}_{d}}_{\bf v}(G)$.
\end{proof}

\begin{corollary}\label{coro314}
Let $G$ be a compact metrizable abelian group, and let $\mathfrak{Count}(G)$ be the set of all countable subgroups of $G$. Then, $\mathfrak{Count}(G) \subseteq \mathfrak{Char}(G)\subseteq \mathfrak{Char}^{\mathcal{I}_d}(G).$
\end{corollary}

In general, $\mathfrak{Char}(\mathbb{T}) \nsubseteq \mathfrak{Count}(\mathbb{T})$. For instance, the subgroup $t_{(n!)}(\mathbb{T})$ is uncountable. Consequently, for the circle group $\mathbb{T}$, we have the following corollary.

\begin{corollary}\label{co314}
$\mathfrak{Count}(\mathbb{T}) \subsetneq \mathfrak{Char}(\mathbb{T})\subsetneq \mathfrak{Char}^{\mathcal{I}_d}(\mathbb{T}).$
\end{corollary}

The answer to the following question is still unknown to us.

\begin{question}
Does $\mathfrak{Char}(G)\subseteq \mathfrak{Char}^{\mathcal{I}}(G)$ hold for every analytic $P$-ideal $\mathcal{I}$ on \(\mathbb{N}\) and every topological abelian group $G$?
\end{question}

\section{Compact case: two main results}
It is known that if $G$ is a compact abelian group, then $G=s_{{\bf u}}(G)$ if and only if the sequence $\textbf{u}$ is eventually null \cite[Corollary 1.1.9]{Im} (see also \cite[Proposition 3]{DGI}).
A natural question is to determine the statistical counterpart of this result, that is, under what conditions the entire such group $G$ is statistically characterized. The following theorem, which is the first main result of this section, provides the answer.
\begin{theorem}\label{th401}
If $G$ is a compact abelian group, then $G=s^{{\mathcal{I}_d}}_{{\bf u}}(G)$ if and only if $\{n \in \mathbb{N}: u_n\neq\theta\} \in \mathcal{I}_d$.
\end{theorem}
\begin{proof}
$(\Leftarrow)$ It suffices to prove that $G\subseteq s^{{\mathcal{I}_d}}_{{\bf u}}(G)$. For any $x \in G$ and $\varepsilon>0$, since the set
$\{n \in \mathbb{N}: \|u_n(x)\|\geq \varepsilon\} \subseteq \{n \in \mathbb{N}: u_n\neq\theta\} \in \mathcal{I}_d$, we have $u_{n}(x) \xrightarrow{{\mathcal{I}_d}} 0_{\mathbb{T}}$. Therefore, $x \in s^{{\mathcal{I}_d}}_{{\bf u}}(G),$ which implies that $G\subseteq s^{{\mathcal{I}_d}}_{{\bf u}}(G)$.

$(\Rightarrow)$ In this proof, we identify \(\mathbb{T}\) with the unit circle \(S^1\) in the complex plane, and the group operation is written multiplicatively. Then, \(s^{\mathcal{I}_d}_{\mathbf{u}}(G) = \{x \in G : u_n(x) \xrightarrow{\mathcal{I}_d} 1\}\).
Suppose \(G = s^{\mathcal{I}_d}_{\mathbf{u}}(G)\), and let \(\mu\) be the unique normalized Haar measure on the compact group \(G\). Let \(A = \{n \in \mathbb{N} : u_n \neq \theta\}\).

For each \(m \in \mathbb{N}\), define \(f_m : G \to \mathbb{C}\) by
\[
f_m(x) = \frac{1}{m}\sum_{n=1}^m |u_n(x) - 1|^2,~~\text{for each}~x \in G.
\]
Then \(f_m\) is continuous. Since \(|u_n(x) - 1| \leq 2\), we have \(0 \leq f_m(x) \leq 4\). Next, we prove that \(f_m(x) \to 0\) for every \(x \in G\).

For each \(\varepsilon > 0\), let
\[
B_m = \{n \leq m : |u_n(x) - 1|^2 \geq \varepsilon/2\}, \quad C_m = \{n \leq m : |u_n(x) - 1|^2 < \varepsilon/2\}.
\]
Then
\[
\frac{1}{m}\sum_{n=1}^m |u_n(x) - 1|^2 \leq \frac{1}{m}\sum_{n \in B_m} |u_n(x) - 1|^2 + \frac{1}{m}\sum_{n \in C_m} |u_n(x) - 1|^2 \leq 4 \cdot \frac{|B_m|}{m} + \frac{\varepsilon}{2}.
\]
Since \(G = s^{\mathcal{I}_d}_{\mathbf{u}}(G)\), it is easy to verify that \(|u_n(x) - 1|^2 \xrightarrow{\mathcal{I}_d} 0\). Letting \(m \to \infty\) on both sides of the inequality, by the definition of statistical convergence and the arbitrariness of \(\varepsilon\), we obtain \(f_m(x) \to 0\).

By the linearity of the integral, we have
\[
\int_G f_m(x) \,d\mu = \frac{1}{m} \sum_{n=1}^m \int_G |u_n(x) - 1|^2 \,d\mu.
\]
Moreover,
\[
|u_n(x) - 1|^2 = (u_n(x) - 1)(\overline{u_n(x)} - 1) = 2 - u_n(x) - \overline{u_n(x)}.
\]
Therefore,
\[
\int_G |u_n(x) - 1|^2 \,d\mu = 2\mu(G) - \int_G u_n(x) \,d\mu - \int_G \overline{u_n(x)} \,d\mu.
\]
For every non-trivial character \(u\) on \(G\), we have \(\int_G u(x) \,d\mu = 0\) \cite[Lemma 23.19]{HR}. Thus, if \(n \in A\), \(\int_G |u_n(x) - 1|^2 \,d\mu = 2\); and if \(n \notin A\), \(\int_G |u_n(x) - 1|^2 \,d\mu = 0\).
Hence,
\[
\int_G f_m(x) \,d\mu = \frac{1}{m} \sum_{n=1}^m \int_G |u_n(x) - 1|^2 \,d\mu = 2 \cdot \frac{1}{m} \cdot |A \cap [1,m]|.
\]
Using the Lebesgue dominated convergence theorem, we have
\[
\lim_{m \to \infty} \int_G f_m(x) \,d\mu = \int_G \lim_{m \to \infty} f_m(x) \,d\mu = 0.
\]
Therefore,
\[
\lim_{m \to \infty} \frac{|A \cap [1,m]|}{m} = 0.
\]
This shows that \(A \in \mathcal{I}_d\), which completes the proof.
\end{proof}

Note that without the compactness assumption, the above theorem may fail, as shown in the following example.

\begin{example}
Let $G=\mathbb{R}$ and $\pi: \mathbb{R} \to \mathbb{T}$ be the canonical projection. Define a sequence $\textbf{u}=(u_n) \in \widehat{\mathbb{R}}^{\mathbb{N}}$ by $u_n(x)=\pi(\frac{x}{n})$ for every $n \in \mathbb{N}$. Obviously,
$\mathbb{R}=s^{{\mathcal{I}_d}}_{{\bf u}}(\mathbb{R})$. However, $\{n \in \mathbb{N}: u_n\neq\theta\}=\mathbb{N} \notin \mathcal{I}_d$.
\end{example}

However, the following question remains open.

\begin{question}
Let $\mathcal{I}$ be an analytic $P$-ideal on \(\mathbb{N}\), $G$ a compact abelian group and $\bf u$ a sequence in $\widehat{G}$. Is it true that $G=s^{{\mathcal{I}}}_{{\bf u}}(G)$ if and only if $\{n \in \mathbb{N}: u_n\neq\theta\} \in \mathcal{I}$?
\end{question}

We now turn to the second main result of this section.
\smallskip

Given a sequence ${\bf u}=(u_n)_{n \in \mathbb{N}}$ in $\widehat{G}$,
we define $K_{{\bf{u}}}(G)=\bigcap_{n \in \mathbb{N}}\mbox{ker}~u_n$.
Then $K_{{\bf{u}}}(G)$ is a closed $G_{\delta}$-subgroup of $G$ \cite[Lemma 2.2 (i)]{DG}.
In the sequel, we omit $G$ and write simply $K_{\bf u}$ when the group $G$ is clear from the context. For a subgroup $H$ of a topological abelian group $G$, we denote by $H^{\bot}$ its annihilator.

The following lemma will be frequently used in the subsequent proofs, which can be found in the proof of \cite[Lemma 2.2 (i)]{DG}.

\begin{lemma}\label{lem302}
Let $G$ be a compact abelian group and $H$ a closed subgroup of $G$. Then
$H$ is a $G_{\delta}$-set of $G$ if and only if $G/H$ is metrizable.
\end{lemma}

\begin{lemma}\label{pro201}
Let $G_1$, $G_2$ be topological abelian groups, and let ${\bf{v}}=(v_n)$ be a sequence in $\widehat{G_2}$. If $f: G_1 \to G_2$ is a continuous homomorphism, then $s^{\mathcal{I}_d}_{\hat{f}{(\bf v)}}(G_1)=f^{-1}(s^{\mathcal{I}_d}_{\bf v}(G_2))$, where $\hat{f}:\widehat{G_2} \to \widehat{G_1}$ is defined by $\chi\mapsto\chi\circ f$.
\end{lemma}

\begin{proof}
To prove this lemma, it suffices to note that:
$x \in s^{\mathcal{I}_{d}}_{\hat{f}{(\bf v)}}(G_1)$ $\Leftrightarrow$ $\hat{f}(v_n)(x) \xrightarrow{\mathcal{I}_d} 0_\mathbb{T}$ $\Leftrightarrow$ $v_n(f(x)) \xrightarrow{\mathcal{I}_d} 0_\mathbb{T}$ $\Leftrightarrow$ $f(x) \in s^{\mathcal{I}_{d}}_{\bf v}(G_2)$ $\Leftrightarrow$ $x \in f^{-1}(s^{\mathcal{I}_d}_{\bf v}(G_2))$.
\end{proof}

\begin{proposition}\label{th303}
Let $G$ be a compact abelian group and ${\bf u}=(u_n)$ a sequence in $\widehat{G}$.
Then $K_{{\bf{u}}} \subseteq s^{{\mathcal{I}_d}}_{{\bf u}}(G)$ and $s^{{\mathcal{I}_d}}_{{\bf u}}(G)/K_{{\bf{u}}}$ is a
statistically characterized subgroup of the compact metrizable abelian group $G/K_{{\bf{u}}}$.
\end{proposition}

\begin{proof}
For simplicity, let $H=s^{{\mathcal{I}_d}}_{{\bf u}}(G)$ and $K=K_{{\bf{u}}}$.

Clearly, $K \subseteq H$.
Since $K$ is a closed $G_{\delta}$-subgroup of $G$,
from Lemma \ref{lem302}, $G/K$ is a compact metrizable abelian group.
It remains to prove that $H/K$ is a
statistically characterized subgroup of $G/K$.

Let $q: G\to G/K$ be the canonical projection.
Then, the adjoint homomorphism $\widehat{q}:\widehat{G/K} \to \widehat{G}$ is injective, with image $K^\perp$ in $\widehat{G}$.
It is easy to prove that $u_n \in K^\perp$ for every $n \in \mathbb{N}$.
Thus, there exists a sequence ${\bf{v}}=({v}_n)$ in $\widehat{G/K}$ such that $\widehat{q}({v}_n)=u_n$. Since $q$ is surjective continuous homomorphism, by Lemma \ref{pro201},  we have $H/K=q(H)=s^{{\mathcal{I}_d}}_{{\bf v}}(G/K)$, which completes the proof.
\end{proof}

The following theorem reduces the study of statistically characterized subgroups of compact abelian groups to the compact metrizable case via quotients by $G_{\delta}$-subgroups.

\begin{theorem}\label{th406}
A subgroup $H$ of a compact abelian group $G$ is statistically characterized if and only if $H$ contains a closed $G_{\delta}$-subgroup $K$ of $G$
such that $H/K$ is a statistically characterized subgroup of the compact metrizable abelian group $G/K$.
\end{theorem}

\begin{proof}
($\Rightarrow$)
Suppose that $H$ is statistically characterized by a sequence ${\bf u}$ in $\widehat{G}$.
Let $K=K_{\bf u}$. Then $K$ is a closed $G_{\delta}$-subgroup of $G$ and $K \subseteq H$.
By Proposition \ref{th303}, $H/K$ is a statistically characterized subgroup of the compact metrizable abelian group $G/K$.

($\Leftarrow$) Conversely, suppose that $H$ contains a closed $G_{\delta}$-subgroup $K$ of $G$
such that $H/K$ is a statistically characterized subgroup of the compact metrizable abelian group $G/K$.
Let $q: G \to G/K$ be the canonical projection.
From Lemma \ref{pro201}, $q^{-1}(H/K)$ is a statistically characterized subgroup of $G$.
Since $K\subseteq H$, it follows that $H=q^{-1}(H/K)$, which implies that $H$ is statistically characterized.
\end{proof}

We also require the following lemma.

\begin{lemma}\label{lem407}
If \(G\) is a compact metrizable abelian group, then \(\{0_G\}\) is statistically characterized.
\end{lemma}

\begin{proof}
Since \(G\) is a compact metrizable abelian group, its dual group \(\widehat{G}\) is countable and discrete. Let \(\widehat{G} = \{\chi_1, \chi_2, \dots, \chi_i, \dots\}\) (repeating elements if $\widehat{G}$ is finite).

Let $\{A_i\}_{i \in \mathbb{N}}$ be the partition of $\mathbb{N}$ defined by \(A_i = \{2^{i-1}(2k-1) : k \in \mathbb{N}\}\) for each \(i \in \mathbb{N}\), and note that \(d(A_i) = 1/2^i\).
Define a sequence \(\mathbf{u} = (u_n)\) in \(\widehat{G}\) such that \(u_n = \chi_i\) whenever \(n \in A_i\). We prove that \(\{0_G\} = s_{\mathbf{u}}^{\mathcal{I}_d}(G)\).

Clearly, \(\{0_G\} \subseteq s_{\mathbf{u}}^{\mathcal{I}_d}(G)\).
For the converse inclusion, let $x \in s_{\mathbf{u}}^{\mathcal{I}_d}(G)$ with \(x \neq 0_G\). Since \(\widehat{G}\) separates points of \(G\), there exists \(\chi_{i_0} \in \widehat{G}\) such that \(\chi_{i_0}(x) \neq 0_{\mathbb{T}}\). Thus, there exists \(\varepsilon_{0} > 0\) such that \(\|\chi_{i_0}(x)\| \ge \varepsilon_{0}\).
For all \(n \in A_{i_0}\), we have \(\|u_n(x)\| = \|\chi_{i_0}(x)\| \ge \varepsilon_{0}\), which implies
\[
 A_{i_0} \subseteq \{n \in \mathbb{N} : \|u_n(x)\| \ge \varepsilon_{0}\}.
\]
Since \(d(A_{i_0}) = 1/2^{i_0} > 0\), the set \(\{n \in \mathbb{N} : \|u_n(x)\| \ge \varepsilon_{0}\} \notin \mathcal{I}_d\). Hence, the sequence \(u_n(x)\) does not statistically converge to \(0_{\mathbb{T}}\), which is a contradiction. Therefore, \(\{0_G\} = s_{\mathbf{u}}^{\mathcal{I}_d}(G)\).
\end{proof}

The following theorem is the second main result of this section, which provides the statistical counterpart to \cite[Proposition 2.3]{DG}.

\begin{theorem}\label{th407}
A closed subgroup $H$ of a compact abelian group $G$ is statistically characterized if and only if $H$ is a $G_{\delta}$-subgroup of $G$.
\end{theorem}

\begin{proof}
$(\Rightarrow)$ Assume that $H$ is statistically characterized by a sequence ${\bf u}$ in $\widehat{G}$.
Then $K_{\bf u} \subseteq H$, and $K_{{\bf{u}}}$ is a closed $G_{\delta}$-subgroup of $G$.
By Lemma \ref{lem302}, $G/K_{\bf u}$ is metrizable.
Since $K_{\bf u}$ is compact in $G$, $H/K_{\bf u}$ is a closed subgroup of $G/K_{\bf u}$.
From \cite[Proposition 3.3.19]{AT}, we have $G/H\cong(G/K_{\bf u})/(H/K_{\bf u})$ is metrizable. Applying Lemma \ref{lem302} once more, we conclude that $H$ is a $G_{\delta}$-subgroup of $G$.

\((\Leftarrow)\) Let \(H\) be a closed \(G_\delta\)-subgroup of \(G\). By Lemma \ref{lem302} and Lemma \ref{lem407}, $\{0_{G/H}\}$ is a statistically characterized subgroup of the compact metrizable abelian group \(G/H\). It follows from Theorem \ref{th406} that \(H\) is a statistically characterized subgroup of \(G\).
\end{proof}

In fact, Theorem \ref{th407} remains true for every analytic $P$-ideal $\mathcal{I}$ on \(\mathbb{N}\).

\begin{lemma}\label{lem408}
Let \(G\) be a compact metrizable abelian group. For every analytic $P$-ideal $\mathcal{I}$ on \(\mathbb{N}\), \(\{0_G\}\) is $\mathcal{I}$-characterized.
\end{lemma}

\begin{proof}
Let $\mathcal{I}$ be an analytic $P$-ideal on \(\mathbb{N}\). Then, by Theorem \ref{th515},
there exists a finite lscsm \(\varphi\) on $\mathbb{N}$ such that \(\mathcal{I} = \mathrm{Exh}(\varphi)\).

\begin{claim*}
There exists a partition \(\{A_i\}_{i \in \mathbb{N}}\) of \(\mathbb{N}\) such that \(A_i \notin \mathcal{I}\) for all \(i \in \mathbb{N}\).
\end{claim*}

Let \(T_n = \mathbb{N} \setminus [1, n]\). Since \(\varphi\) is a finite submeasure, the sequence \((\varphi(T_n))\) is decreasing and bounded below by $0$. Hence, its limit exists, and we define
\[
 c = \lim_{n \to \infty} \varphi(T_n).
\]
Since \(\mathbb{N} \notin \mathcal{I}\), we have \(c > 0\). Therefore, \(\varphi(T_n) \ge c\) for all \(n \in \mathbb{N}\).

Choose \(\eta\) such that \(0 < \eta < c\).
We will recursively construct a strictly increasing sequence of integers \(0 = n_0 < n_1 < n_2 < \cdots\) such that \(\varphi(I_r) > \eta\) for all $r \in \mathbb{N}$, where \(I_r = [n_{r-1}+1, n_r]\).

Let \(n_0 = 0\). Suppose \(n_{r-1}\) has been chosen. Since \(\varphi(T_{n_{r-1}}) \ge c > \eta\), by the lower semicontinuity of \(\varphi\), we have
\[
 \lim_{m \to \infty} \varphi([n_{r-1}+1, m]) \ge \varphi\left( \bigcup_{m > n_{r-1}} [n_{r-1}+1, m] \right) = \varphi(T_{n_{r-1}}) \ge c > \eta.
\]
Thus, there exists \(n_r > n_{r-1}\) such that \(\varphi(I_r) > \eta\). This completes the recursion.

Note that \(\{I_r\}_{r \in \mathbb{N}}\) forms a partition of $\mathbb{N}$. Now, take another partition \(\{J_i\}_{i \in \mathbb{N}}\) of \(\mathbb{N}\) such that each $J_i$ is infinite, and let
\[
 A_i = \bigcup_{r \in J_i} I_r.
\]
Then \(\{A_i\}_{i \in \mathbb{N}}\) is also a partition of \(\mathbb{N}\). Furthermore, since each \(J_i\) is infinite and \(I_r \neq \emptyset\), every \(A_i\) is an infinite set.

Finally, we show that $A_i \notin \mathcal{I}$ for all $i \in \mathbb{N}$. Fix \(i \in \mathbb{N}\). For any \(n \in \mathbb{N}\), since \(n_r \to \infty\) and \(J_i\) is infinite, there exists an index \(r \in J_i\) such that \(n_{r-1}+1 > n\). Hence, \(I_r \subseteq A_i \setminus [1, n]\), which implies
\[
 \varphi(A_i \setminus [1, n]) \ge \varphi(I_r) > \eta.
\]
Taking the limit inferior as \(n \to \infty\), we obtain \(\liminf_{n \to \infty} \varphi(A_i \setminus [1, n]) \ge \eta > 0\). Therefore, \(A_i \notin \mathcal{I}\). This proves the claim.

The remaining proof is analogous to that of Lemma \ref{lem407}, so we omit it.
\end{proof}

\begin{theorem}\label{th409}
Let $\mathcal{I}$ be an analytic $P$-ideal on \(\mathbb{N}\) and let $G$ be a compact abelian group. Then, a closed subgroup $H$ of $G$ is $\mathcal{I}$-characterized if and only if $H$ is a $G_{\delta}$-subgroup of $G$.
\end{theorem}

\begin{proof}
Clearly, Lemma \ref{pro201} and Proposition \ref{th303} hold for any ideal $\mathcal{I}$ on $\mathbb{N}$. Thus, Theorem \ref{th406} also holds for any ideal $\mathcal{I}$. By applying Lemma \ref{lem408}, the remainder of the proof is analogous to that of Theorem \ref{th407} and is therefore omitted.
\end{proof}

\section{Compact metrizable case: Polishability of statistically characterized subgroups}
The notion of Polishable subgroup was introduced in \cite{KL}.

\begin{definition}\label{def303}
A subgroup \(H\) of a Polish group \(G\) is called \textit{Polishable} if \(H\) satisfies one of the following equivalent conditions:
\begin{enumerate}
    \item[(1)] there exists a Polish group topology \(\tau\) on \(H\) having the same Borel sets as \(H\) when considered as a topological subgroup of \(G\);
    \item[(2)] there exists a continuous isomorphism from a Polish group \(P\) to \(H\);
    \item[(3)] there exists a continuous surjective homomorphism from a Polish group \(P\) onto \(H\).
\end{enumerate}

It is a folklore fact that the topology making a subgroup \(H\) Polishable is unique (see \cite{S} for an explicit proof).
\end{definition}

For a compact metrizable abelian group \(G\) and a sequence \(\mathbf{u}\) in \(\widehat{G}\), there exists a metric \(\varrho_{\mathbf{u}}\) on \(G\) (see \cite{DG,DI}) that induces a finer group topology \(\tau_{\mathbf{u}}\), under which \(s_{\mathbf{u}}(G)\) is a Polishable subgroup of $G$.
Recently, Leonetti proved that for any analytic \(P\)-ideal \(\mathcal{I}\) on $\mathbb{N}$, the \(\mathcal{I}\)-characterized subgroups of \(\mathbb{T}\) are Polishable\cite{L}. Using analogous methods, we can prove that the same holds for compact metrizable abelian groups. To this end, we first recall the following key proposition and the method applied to $\mathbb{T}$.

\begin{proposition}\cite[Proposition 4.1]{L}\label{pro501}
Let \(f : X \to Y\) be a continuous homomorphism between Polish groups \(X\) and \(Y\). If \(K\) is a Polishable subgroup of \(Y\), then \(f^{-1}(K)\) is a Polishable subgroup of \(X\).
\end{proposition}

Every analytic \(P\)-ideal \(\mathcal{I}\) on \(\mathbb{N}\) is of the form \(\text{Exh}(\varphi)\) for some finite lscsm \(\varphi\) on \(\mathbb{N}\). Replacing \(\varphi\) by the finite lscsm \(\varphi'\) defined by \(\varphi'(A) := \varphi(A) + \sum_{n \in A} 2^{-n}\) for each \(A \in \mathcal{P}(\mathbb{N})\), Leonetti defined a translation-invariant metric \(d_{\varphi'}\) on \(\mathbb{T}^{\mathbb{N}}\), given by
\[
d_{\varphi'}(a, b) := \inf\{\varepsilon > 0 : \varphi'(A_\varepsilon(a - b)) \le \varepsilon\},
\]
where $A_\varepsilon(a - b) := \{k \in \mathbb{N} : \|a_k - b_k\| \ge \varepsilon\}$ for $a=(a_k), b=(b_k) \in \mathbb{T}^{\mathbb{N}}$.

Then, $(\mathbb{T}^{\mathbb{N}},d_{\varphi'})$ is a Polish group, and
\[
c_0(\mathcal{I}) = \{a = (a_k) \in \mathbb{T}^{\mathbb{N}} : (a_k) \xrightarrow{\mathcal{I}} 0_{\mathbb{T}}\}
\]
is a Polishable subgroup of $(\mathbb{T}^{\mathbb{N}}, \tau)$ \cite[Theorem 2.11 (ii)]{L}, where \(\tau\) denotes the product topology on \(\mathbb{T}^{\mathbb{N}}\) induced by the norm \(\|\cdot\|\) on \(\mathbb{T}\).

For each \(\mathbf{a} \in \mathbb{Z}^{\mathbb{N}}\), define a continuous homomorphism
\[
\Phi_{\mathbf{a}} : (\mathbb{T},\|\cdot\|) \to (\mathbb{T}^{\mathbb{N}}, \tau),\quad \Phi_{\mathbf{a}}(x) = (a_k x)_{k \in \mathbb{N}}.
\]
Observe that \(t_{\mathbf{a}}^{\mathcal{I}}(\mathbb{T}) = \Phi_{\mathbf{a}}^{-1}(c_0(\mathcal{I}))\). By Proposition \ref{pro501}, \(t_{\mathbf{a}}^{\mathcal{I}}(\mathbb{T})\) is a Polishable subgroup of $(\mathbb{T},\|\cdot\|)$ \cite[Theorem 2.11]{L}.
Moreover, by \cite[Remark 4.2]{L}, the subgroup \(t_{\mathbf{a}}^{\mathcal{I}}(\mathbb{T})\) becomes Polishable with respect to the metric $\delta_{\varphi', \mathbf{a}}$ defined by
\[
\delta_{\varphi', \mathbf{a}}(x, y) := \|x - y\| + d_{\varphi'}(\Phi_{\mathbf{a}}(x), \Phi_{\mathbf{a}}(y))
\]
for each $x, y\in t_{\mathbf{a}}^{\mathcal{I}}(\mathbb{T})$.
\smallskip

Now, we extend it to arbitrary compact metrizable abelian groups.

\begin{theorem}
Let \(\mathcal{I}\) be an analytic \(P\)-ideal on \(\mathbb{N}\) and \(G\) a compact metrizable abelian group equipped with a compatible translation-invariant metric \(d_G\).
For every \(\mathbf{u} \in \widehat{G}^{\mathbb{N}}\), define a continuous homomorphism
\[
\Phi_{\mathbf{u}} : (G, d_G) \to (\mathbb{T}^{\mathbb{N}},\tau), \quad \Phi_{\mathbf{u}}(x) = (u_k(x))_{k \in \mathbb{N}}.
\]
Observe that \(s_{\mathbf{u}}^{\mathcal{I}}(G) = \Phi_{\mathbf{u}}^{-1}(c_0(\mathcal{I}))\). Then $s_{\mathbf{u}}^{\mathcal{I}}(G)$ is Polishable, and the subgroup $s_{\mathbf{u}}^{\mathcal{I}}(G)$ becomes Polishable with respect to the metric $\delta_{\varphi', \mathbf{u}}$ defined by
\[
\delta_{\varphi', \mathbf{u}}(x, y) := d_G(x, y) + d_{\varphi'}(\Phi_{\mathbf{u}}(x), \Phi_{\mathbf{u}}(y))
\]
for each $x, y\in s_{\mathbf{u}}^{\mathcal{I}}(G)$.
\end{theorem}

\begin{proof}
Since $\Phi_{\mathbf{u}}$ is a continuous homomorphism between the Polish groups $(G, d_G)$ and $(\mathbb{T}^{\mathbb{N}},\tau)$, and $c_0(\mathcal{I})$ is a Polishable subgroup of $(\mathbb{T}^{\mathbb{N}},\tau)$, by Proposition \ref{pro501}, \(s_{\mathbf{u}}^{\mathcal{I}}(G) = \Phi_{\mathbf{u}}^{-1}(c_0(\mathcal{I}))\) is a Polishable subgroup of $(G,d_G)$.
By \cite[Remark 4.2]{L}, the subgroup $s_{\mathbf{u}}^{\mathcal{I}}(G)$ becomes Polishable with respect to the metric $\delta_{\varphi', \mathbf{u}}$ defined by
\[
\delta_{\varphi', \mathbf{u}}(x, y) := d_G(x, y) + d_{\varphi'}(\Phi_{\mathbf{u}}(x), \Phi_{\mathbf{u}}(y))
\]
for each $x, y\in s_{\mathbf{u}}^{\mathcal{I}}(G)$.
\end{proof}

A non-empty compact subset \(K\) of an infinite compact metrizable abelian group \(G\) is called a \textit{Kronecker set}, if for every continuous function \(f : K \to \mathbb{T}\) and \(\varepsilon > 0\) there exists a character \(u \in \widehat{G}\) such that
\[
\max\{\|f(x) - u(x)\| : x \in K\} < \varepsilon.
\]
If \(K\) is an uncountable Kronecker set in \(G\), then \(\langle K \rangle\) is not Polishable \cite[Theorem 2]{G}.

\begin{corollary}
Let \(\mathcal{I}\) be an analytic \(P\)-ideal on \(\mathbb{N}\) and let $G$ be a compact metrizable abelian group. If $K$ is an uncountable Kronecker set in $G$, then $\langle K \rangle$ is not $\mathcal{I}$-characterized.
\end{corollary}

The above metric \(\delta_{\varphi', \mathbf{u}}\) depends on the metric $d_{\varphi'}$, which is somewhat complicated in form and relies on the submeasure \(\varphi\). In the rest of this section, we focus on the specific case \(\mathcal{I} = \mathcal{I}_d\). We aim to construct a new metric on \(s_{\mathbf{u}}^{\mathcal{I}_d}(G)\) that does not rely on \(\varphi\), making \(s_{\mathbf{u}}^{\mathcal{I}_d}(G)\) also a Polishable subgroup. Although this new metric induces the same topology as \(\delta_{\varphi', \mathbf{u}}\) (since the topology making a subgroup Polishable is unique), its explicit construction is simpler.

To this end, we first establish some preliminary results.

\begin{theorem}\label{th504}
Let $X=\mathbb{T}^{\mathbb{N}}$. Define $\rho: X \times X \to \mathbb{R}$ by
$$\rho(a,b)=\sup_{n \in \mathbb{N}}\left\{\dfrac{1}{n}\sum_{k=1}^n\|a_k-b_k\|\right\},$$
where $a=(a_k), b=(b_k) \in X$. Then $\rho: X \times X \to \mathbb{R}$ is a translation-invariant metric on $X$, and $(X,\rho)$ is complete.
\end{theorem}

\begin{proof}
We divide the proof into two steps.

\begin{step}
$\rho$ is a translation-invariant metric on $X$.
\end{step}

First, since $\|a_k-b_k\|\leq 1/2$ for all $k \in \mathbb{N}$, we have $\dfrac{1}{n}\sum\limits_{k=1}^n\|a_k-b_k\|\leq 1/2$ for every $n \in \mathbb{N}$. Thus, $0\leq\rho(a,b)\leq 1/2$.

Moreover, $\rho(a,b)=0$ if and only if $\sup\limits_{n \in \mathbb{N}}\left\{\dfrac{1}{n}\sum\limits_{k=1}^n\|a_k-b_k\|\right\}=0$, which holds precisely when $\|a_k - b_k\|=0$ for all $k \in \mathbb{N}$, i.e., $a=b$.

The symmetry condition $\rho(a,b)=\rho(b,a)$ follows immediately from the symmetry of the norm $\|\cdot\|$ on $\mathbb{T}$.

For the triangle inequality, take any $a,b,c \in X$.  By the triangle inequality for the norm on $\mathbb{T}$, we have
$$
\|a_k-c_k\|
\leq
\|a_k-b_k\|+\|b_k-c_k\|.
$$
Thus, for all $n \in \mathbb{N}$, it follows that
$$
\frac1n\sum_{k=1}^n\|a_k-c_k\|
\le
\frac1n\sum_{k=1}^n\|a_k-b_k\|
+
\frac1n\sum_{k=1}^n\|b_k-c_k\|
\leq \rho(a,b)+\rho(b,c).
$$
Taking the supremum over $n$, we obtain
$$\rho(a,c)\le \rho(a,b)+\rho(b,c).$$

Therefore, $\rho$ is a metric on $X$, and $\rho$ is translation-invariant since $\|\cdot\|$ is translation-invariant.

\begin{step}
$(X,\rho)$ is complete.
\end{step}

Let $(a^{(j)})_{j\in \mathbb{N}}$ be a $\rho$-Cauchy sequence in $X$, and denote
$$
a^{(j)}=(a_k^{(j)})_{k\in \mathbb{N}}.
$$
Fix $k \in \mathbb{N}$. By the definition of $\rho$,
$$
\frac1k
\|a_k^{(j)}-a_k^{(m)}\|
\leq
\frac1k
\sum_{i=1}^k
\|a_i^{(j)}-a_i^{(m)}\|
\leq
\rho(a^{(j)},a^{(m)}).
$$
Therefore,
$$
\|a_k^{(j)}-a_k^{(m)}\|
\le
k\,\rho(a^{(j)},a^{(m)}).
$$
Since $(a^{(j)})_{j \in \mathbb{N}}$ is a $\rho$-Cauchy sequence, for a fixed $k$, the sequence $(a^{(j)}_{k})_{j \in \mathbb{N}}$ is a
Cauchy sequence in $\mathbb{T}.$ By the completeness of $\mathbb{T}$, there exists $a_k\in\mathbb{T}$ such that
$$
a_k^{(j)}\to a_k~(j \to \infty).
$$
Let
$$
a=(a_k)_{k\in \mathbb{N}}\in X.
$$
We next show that
$$
\rho(a^{(j)},a)\to 0~(j \to \infty).
$$

Given $\varepsilon>0$, since $(a^{(j)})_{j \in \mathbb{N}}$ is a $\rho$-Cauchy sequence, there exists $J \in \mathbb{N}$ such that for all $j,m \geq J$,
$$
\rho(a^{(j)},a^{(m)})<\varepsilon/2.
$$
Fix $j\geq J$. For every $n \in \mathbb{N}$, we have
$$
\frac1n
\sum_{k=1}^n
\|a_k^{(j)}-a_k^{(m)}\|
<\varepsilon/2.
$$
Fixing $n$ and letting $m \to \infty$, since the sum contains only finitely many terms, we obtain
$$
\frac1n
\sum_{k=1}^n
\|a_k^{(j)}-a_k\|
\le\varepsilon/2.
$$
Taking the supremum over $n$, we obtain
$$
\rho(a^{(j)},a)\le\varepsilon/2.
$$
Thus, for each $\varepsilon>0$, when $j$ is sufficiently large, we have
$\rho(a^{(j)},a)\le\varepsilon/2<\varepsilon$, and hence
$$
\rho(a^{(j)},a)\to 0.
$$
Therefore, $(X, \rho)$ is complete.
\end{proof}

\begin{theorem}
$(c_0(\mathcal{I}_d),\rho)$ is a Polish group.
\end{theorem}

\begin{proof}
By Theorem \ref{th504}, to prove that $(c_0(\mathcal{I}_d),\rho)$ is a Polish group, it suffices to show that $c_0(\mathcal{I}_d)$ is closed in $(X,\rho)$ and $(c_0(\mathcal{I}_d),\rho)$ is separable.
\setcounter{claim}{0}
\begin{claim}
$c_0(\mathcal{I}_d)$ is closed in $(X,\rho)$.
\end{claim}

Let $(a^{(m)})$ be a sequence in $c_0(\mathcal{I}_d)$ satisfying $\rho(a^{(m)}, a)\to 0$ as $m \to \infty$, where $a=(a_k), a^{(m)}=(a^{(m)}_{k}) \in X$. To prove that $a \in c_0(\mathcal{I}_d)$,
it suffices to show that for any given $\varepsilon>0$, the set
$A_{\varepsilon}=\{k \in \mathbb{N}: \|a_k\|\geq\varepsilon\} \in \mathcal{I}_d$.

For each $\delta>0$, since $\rho(a^{(m)}, a) \to 0$, there exists $m_0 \in \mathbb{N}$ such that
$$\rho(a^{(m_0)}, a) < \delta\varepsilon/2.$$
By the definition of $\rho$, for every $n \in \mathbb{N}$, we have
$$\frac{1}{n} \sum_{k=1}^n \|a_k - a_k^{(m_0)}\| \le \rho(a^{(m_0)}, a) < \dfrac{\delta\varepsilon}{2}.$$
Let
$$C_{m_0}= \left\{ k \in \mathbb{N} : \|a_k - a_k^{(m_0)}\| \ge \frac{\varepsilon}{2} \right\},$$
then for every $n \in \mathbb{N}$, we have
$$|C_{m_0} \cap [1,n]| \cdot \frac{\varepsilon}{2}\leq \sum_{\substack{k \in C_{m_0} \\ k \le n}} \|a_k - a_k^{(m_0)}\| \leq \sum_{k=1}^n \|a_k - a_k^{(m_0)}\|.$$
Therefore,
$$|C_{m_0} \cap [1,n]| \cdot \frac{\varepsilon}{2} \le n\cdot \dfrac{\delta\varepsilon}{2} \implies \frac{|C_{m_0} \cap [1,n]|}{n} \le \delta.$$
This implies that $\overline{d}(C_{m_0})\leq \delta$.

On the other hand, for each $m \in \mathbb{N}$, since $a^{(m)} \in c_0(\mathcal{I}_d)$, we have $B_{m}=\{k \in \mathbb{N}: \|a_k^{(m)}\| \geq\varepsilon/2\}\in \mathcal{I}_{d}$.
It is easy to verify that $A_{\varepsilon}\subseteq B_{m_0} \cup C_{m_0}$, which implies that
$\overline{d}(A_{\varepsilon})\leq\overline{d}(B_{m_0})+\overline{d}(C_{m_0})\leq\delta$.
Since $\delta>0$ is arbitrary, we obtain $\overline{d}(A_{\varepsilon})=0$, that is $A_{\varepsilon} \in \mathcal{I}_{d}$. Therefore, $c_0(\mathcal{I}_d)$ is closed in $(X,\rho)$.

\begin{claim}
$(c_0(\mathcal{I}_d),\rho)$ is separable.
\end{claim}

In this proof, we identify $\mathbb{T}$ with $[0,1)$ for simplicity of notation.

Let
$$
C=
\left\{
c=(c_k)\in c_0(\mathcal{I}_d):
c_k\in\mathbb{Q}/\mathbb{Z},
\exists K \in \mathbb{N}, \forall k \geq K, c_k=0
\right\}.
$$
It is clear that the set $C$ is countable. Next, we prove that $C$ is dense in $c_0(\mathcal{I}_d)$.
To see this, it suffices to show that for each $a \in c_0(\mathcal{I}_d)$ and $\varepsilon>0$, there exists $c \in C$ such that
$\rho(a,c)<\varepsilon$.

Let $a=(a_k) \in c_0(\mathcal{I}_d)$ and $\varepsilon>0$ be given, and set $\eta=\varepsilon/6$. Since $(a_k)\xrightarrow{\mathcal{I}_d} 0$, we have $\{k \in \mathbb{N}: \|a_k\|\geq \eta\} \in \mathcal{I}_{d}$.
By the definition of statistical convergence, there exists $M\in \mathbb{N}$ such that for all $n \geq M$, we have
$$
\frac1n
\left|
\left\{
k\le n:\|a_k\|\ge\eta
\right\}
\right|
<\eta.
$$
Fix $m >M$ and define
$$
a^{[m]}=(a_1,\ldots,a_m,0,0,\ldots),
$$
then $a^{[m]}\in c_0(\mathcal{I}_d)$. For each $n \in \mathbb{N}$, if $n \leq m$, then
$$
\frac1n\sum_{k=1}^n
\|a_k-a_k^{[m]}\|=0.
$$
If $n>m$, then
$$
\frac1n\sum_{k=1}^n
\|a_k-a_k^{[m]}\|
=
\frac1n\sum_{k=m+1}^n\|a_k\|.
$$
Divide the right-hand side of the equation into two cases: $\|a_k\|<\eta$ and $\|a_k\|\ge\eta$ (noting that $\|a_k\|\leq 1/2$), then
$$
\begin{array}{rl}
\displaystyle \frac1n\sum_{k=m+1}^n\|a_k\|
& \displaystyle \le
\eta
+
\frac12\cdot
\frac1n
\left|
\left\{
k\le n:\|a_k\|\ge\eta
\right\}
\right| \\[2mm]
& \displaystyle <
\eta+\frac{\eta}{2}
=
\frac{3\eta}{2}
=
\frac{\varepsilon}{4}.
\end{array}
$$
Therefore,
$$
\rho(a,a^{[m]})\le\frac{\varepsilon}{4}<\frac{\varepsilon}{2}.
$$

Since $\mathbb{Q}/\mathbb{Z}$ is dense in $\mathbb{T}$, we can choose
$$
q_1,\ldots,q_m\in\mathbb{Q}/\mathbb{Z}
$$
such that
$$
\|a_k-q_k\|<\frac{\varepsilon}{3},
\qquad
1\le k\le m.
$$
Let
$$
c=(q_1,\ldots,q_m,0,0,\ldots).
$$
Clearly, $c\in C$. For every $n\in \mathbb{N}$,
$$
\begin{array}{rl}
\displaystyle \frac1n
\sum_{k=1}^n
\|a_k^{[m]}-c_k\|
& \displaystyle =
\frac1n
\sum_{k=1}^{\min\{n,m\}}
\|a_k-q_k\| \\[2mm]
& \displaystyle \le
\frac{\min\{n,m\}}{n}\cdot\frac{\varepsilon}{3} \\[2mm]
& \displaystyle \le\frac{\varepsilon}{3}.
\end{array}
$$
Therefore,
$$
\rho(a^{[m]},c)\le\frac{\varepsilon}{3}<\frac{\varepsilon}{2}.
$$
By the triangle inequality,
$$
\rho(a,c)
\le
\rho(a,a^{[m]})+\rho(a^{[m]},c)
<\varepsilon.
$$
Hence, $C$ is dense in $c_0(\mathcal{I}_d)$, and then $c_0(\mathcal{I}_d)$ is separable.
\end{proof}

We are now ready to establish our main result.

\begin{theorem}\label{th511}
Let \(G\) be a compact metrizable abelian group with a compatible translation-invariant metric \(d_G\), and ${\bf u}=(u_n)$ a sequence in $\widehat{G}$. Equip $G$ with the translation-invariant metric $\delta_{\bf u}$ defined by
$$\delta_{\bf u}(x,y)=d_G(x,y)+\rho(\Phi_{\bf u}(x),\Phi_{\bf u}(y))~\text{for}~x, y \in G.$$
Then $(s_{\mathbf{u}}^{\mathcal{I}_d}(G),\delta_{\bf u})$ is a Polish group, and hence $s_{\mathbf{u}}^{\mathcal{I}_d}(G)$ is a Polishable subgroup of $(G,d_G)$.
\end{theorem}
\begin{proof}
Let $Z=G\times c_0(\mathcal{I}_d)$. For each $(x,a)$ and $(y,b)\in Z$, we define
$$d_Z\left((x,a),(y,b)\right)=d_G(x,y) + \rho(a,b).$$
Then $d_{Z}$ is a metric on $Z$, and the topology induced by $d_Z$ coincides with the product topology on $(G,d_G) \times (c_0(\mathcal{I}_d),\rho)$. Since $(G,d_G)$ and $(c_0(\mathcal{I}_d),\rho)$ are Polish groups, $(Z,d_Z)$ is a Polish group.
Let
$$
\Gamma=
\left\{
\left(x,a \right)\in G\times c_0(\mathcal{I}_d):
x\in G, a=\Phi_{\bf u}(x)
\right\}.
$$
It is easy to verify that $\Gamma$ is a subgroup of $G \times c_0(\mathcal{I}_d)$.

For every $k \in \mathbb{N}$, define the projection
$$
p_k:(c_0(\mathcal{I}_d),\rho)\to(\mathbb{T},\|\cdot\|),~~p_k(a)=a_k.
$$
Since
$$
\|p_k(a)-p_k(b)\|
=
\|a_k-b_k\|
\le
k\,\rho(a,b),
$$
$p_k$ is continuous.
It follows that the mapping $F_k:(Z,d_Z) \to (\mathbb{T},\|\cdot\|)$, $(x,a)\mapsto u_k(x)-p_k(a)$ is continuous, so
$$\ker{F_k}=\{(x,a)\in G \times c_0(\mathcal{I}_d): u_k(x)=p_k(a)\}$$
is closed in $(Z,d_Z)$. Therefore,
$$\Gamma=\bigcap_{k\in \mathbb{N}}\ker{F_k}$$
is closed in $(Z,d_Z)$, so $(\Gamma,d_Z)$ is a Polish group.
Define
$$F:(s_{\mathbf{u}}^{\mathcal{I}_d}(G),\delta_{\bf{u}}) \to (\Gamma, d_Z),~~x \mapsto (x,\Phi_{\bf u}(x)).$$
It is easy to verify that $F$ is a bijection, and that for each $x, y \in s_{\mathbf{u}}^{\mathcal{I}_d}(G)$,
$$\delta_{\bf u}(x,y)=d_G(x,y)+\rho(\Phi_{\bf u}(x),\Phi_{\bf u}(y))=d_Z(F(x),F(y)).$$
Therefore, $F$ is an isometric isomorphism, which implies that $(s_{\mathbf{u}}^{\mathcal{I}_d}(G),\delta_{\bf{u}})$ is a Polish group, and hence $s_{\mathbf{u}}^{\mathcal{I}_d}(G)$ is a Polishable subgroup of $(G,d_G)$.
\end{proof}
\vspace{0.3cm}

\noindent\textbf{Remark.}\quad
R. Filip\'ow et al. (\href{https://arxiv.org/abs/2607.12192v2}{arXiv:2607.12192v2}) studied related inclusions of \(\mathcal{I}\)-characterized subgroups of the circle group via Rudin--Keisler reductions and meager ideals. Their Theorem~2.6 and Corollary~2.7 also give affirmative answers to \cite[Question 7.12 and 7.13]{DSG}. In contrast, our proof of Theorem \ref{th311} is carried out in general topological abelian groups \(G\) by an explicit block construction with respect to \(\mathcal{I}_d\).
\vspace{0.3cm}

\noindent{\textbf{Acknowledgements}}\quad
The authors would like to express their gratitude to Jiewen Chen for her careful reading of the manuscript and valuable suggestions.

\end{document}